\documentclass[10pt]{amsart}

\usepackage{amsmath,amssymb,amsthm}
\usepackage[hidelinks]{hyperref}
\newtheorem{theorem}{Theorem}[section]
\newtheorem{proposition}[theorem]{Proposition}
\newtheorem{lemma}[theorem]{Lemma}
\newtheorem{corollary}[theorem]{Corollary}
\theoremstyle{definition}

\theoremstyle{remark}
\newtheorem{remark}[theorem]{Remark}
\newcommand{\PP}{\mathbf P}

\title[Odd-Degree Unirationality of Special Cubic Fourfolds]
{Odd-Degree Unirationality of Special Cubic Fourfolds}
\author{Sumit K Singh}
\address{Department of Mathematics, Rutgers University, Piscataway, NJ 08854}
\email{ss4681@rutgers.edu}

\begin{document}
\begin{abstract}
We prove that every smooth complex cubic fourfold in a Hassett divisor \(\mathcal C_d\) with \(d\equiv 2\pmod 4\) admits a unirational parametrization of odd degree. For a general member of \(\mathcal C_d\), a single scroll suffices and yields a  explicit degree bound.
\end{abstract}
\maketitle

\tableofcontents

\section{Introduction}

Every smooth complex cubic fourfold \(X\subset\mathbb P^5\) admits
a unirational parametrization of degree two. Indeed, projection
from a line on \(X\) gives a conic bundle with a rational
bisection~\cite[Theorem~2.2]{ACTP}. It is natural to ask which
cubic fourfolds also admit a unirational parametrization of odd degree.

The existence of such a parametrization has consequences for the
Chow group of zero-cycles. Recall that \(X\) is \emph{universally
\(\mathrm{CH}_0\)-trivial} if the degree homomorphism
\[
  \deg\colon \mathrm{CH}_0(X_K)\longrightarrow\mathbb Z
\]
is an isomorphism for every field extension \(K/\mathbb C\).
By resolution of indeterminacy and the projection formula, the
degree of any unirational parametrization of \(X\) annihilates
the kernel of this homomorphism. Thus, a parametrization of odd
degree, together with the degree-two parametrization above,
implies that \(X\) is universally \(\mathrm{CH}_0\)-trivial.

Let \(\mathcal C\) denote the moduli space of smooth complex cubic
fourfolds. For \(X\in\mathcal C\), let
\[
  A(X)=H^4(X,\mathbb Z)\cap H^{2,2}(X)
\]
be the lattice of integral Hodge classes of degree four.
Write \(h=c_1(\mathcal O_X(1))\) and \(H=h^2\). For a very
general cubic fourfold, \(A(X)=\mathbb Z H\). A cubic fourfold
is called \emph{special} if \(\operatorname{rk} A(X)\geq 2\).

Hassett~\cite{Hassett00} initiated the systematic study of special cubic
fourfolds. Let \(\mathcal C_d\subset\mathcal C\) denote the locus
of cubic fourfolds \(X\) for which \(A(X)\) contains a primitive
rank-two sublattice of discriminant \(d\) containing \(H\).
Hassett proved that \(\mathcal C_d\) is a nonempty irreducible
divisor precisely when
\[d>6,\qquad d\equiv 0,2\pmod{6}.\]

Voisin~\cite[Theorem~5.6]{Voisin17} proved that every cubic fourfold
in the locus
\[
  \mathcal V=\bigcup_{d\equiv 2\pmod{4}}\mathcal C_d
\]
is universally \(\mathrm{CH}_0\)-trivial. Motivated by this
result, Hassett raised the following question.

\medskip
\noindent\textbf{Question} (\cite[Question~46]{Hassett16}).
\emph{Does every special cubic fourfold of discriminant
\(d\equiv 2\pmod{4}\) admit a unirational parametrization
of odd degree?}
\medskip

Hassett and Tschinkel~\cite[\S 7]{HassettTschinkel01} introduced a construction
of unirational parametrizations using rational scrolls swept out
by rational curves on the Fano variety of lines \(F_1(X)\).
Given two general points on the scroll, the construction associates to them the residual point of intersection of their joining line with \(X\).

Using the double-point formula, Hassett~\cite[Proposition~38 and
Corollaries~39--40]{Hassett16} obtained unirational parametrizations
of odd degree for general members of \(\mathcal C_d\) with
\[
  d\in\{14,18,26,30,38\}.
\]
Subsequently, Lai~\cite[Theorem~0.1]{Lai17} constructed a
parametrization of degree \(13\) for a general member of
\(\mathcal C_{42}\).

Extending this construction to every cubic fourfold in
$\mathcal V$ presents two difficulties.
First, as Voisin observed \cite[Remark~5.9]{Voisin17},
the rational surfaces arising in this way need not be smooth
or in general position.
Second, the relevant curve class on $F_1(X)$ may decompose
as a sum of rational curves, and none of the corresponding
scrolls need have odd secant order.

In this paper, we overcome both difficulties by establishing parity formulas for secants to an integral surface and for lines joining two distinct integral surfaces. As a consequence, we obtain an affirmative answer to the first part of Hassett’s Question 46.

\begin{theorem}\label{thm:main}
Every smooth complex cubic fourfold $X \in \mathcal{V}$ admits a dominant rational map
\[
\Phi \colon \PP^4 \dashrightarrow X, \qquad \deg \Phi \equiv 1 \pmod{2},
\]
given by residual intersection with the secant lines to a rational scroll or the lines joining two rational scrolls on $X$.
\end{theorem}

And then we conclude with the following corollary. 

\begin{corollary}\label{cor:single-scroll}
Let $\mathcal C_d$ be a Hassett divisor with
$d\equiv 2\pmod 4$, and let $t>\sqrt{2d}$ be the least
integer satisfying $t^2\equiv-d\pmod 3$.
Then every $X\in\mathcal C_d$ with $\operatorname{rk}A(X)=2$
admits a unirational parametrization of odd degree at most
\[
    \frac{t^2}{3}-\frac d6-t+2
\]
induced by the secants to a single rational scroll whose
ruling has Pl\"ucker degree at most $t$.
The same holds for a general member of $\mathcal C_d$.
\end{corollary}

\noindent\textbf{Outline}
In Section~\ref{sec:prelim}, we introduce a quadratic form on \(A(X)\) modulo \(2\) and recall the correspondence between rational curves on the Fano variety of lines and rational scrolls on \(X\). In Section~\ref{sec:unirat}, we conclude by deriving degree bounds and proving Theorem~\ref{thm:main} and Corollary~\ref{cor:single-scroll}.

\medskip
\noindent\textbf{Acknowledgement}
I thank Lev Borisov and Lisa Marquand for giving valuable ideas and insightful discussions. 

\medskip
\noindent\textbf{AI Disclosure}
The author acknowledges the use of AI in the research process and the preparation of this manuscript. The author assumes full responsibility for all content.

\section{Preliminaries}\label{sec:prelim}

We work over \(\mathbb C\). Unless otherwise specified, Chow groups and 
cohomology have integral coefficients. For a vector bundle \(E\), 
\(\mathbb P(E)\) parametrizes lines in its fibers. We retain the notation \(h\), 
\(H=h^2\), and \(A(X)\) from the introduction. For an integral surface 
\(S\subset X\), we write \(S\) for its class in \(A(X)\) when no confusion can arise.

\subsection{The mod-$2$ quadratic form on $A(X)$}

By the Hodge--Riemann bilinear relations, the intersection pairing on $A(X)$ is positive definite. For $Z \in A(X)$, set
\[
d_Z = H \cdot Z, \qquad \delta(Z) = 3Z^2 - d_Z^2, \qquad q(Z) \equiv \frac{\delta(Z)}{2} \pmod{2}.
\]
For \(Z\notin\mathbb ZH\), let \(K\) be the saturation of \(\langle H,Z\rangle\) in \(A(X)\), and let \(k\) denote its index. Then
\[
\delta(Z)
=\operatorname{disc}\langle H,Z\rangle
=k^2\operatorname{disc}K.
\]
By Hassett~\cite[Proposition~3.2.2(4)]{Hassett00}, \(\operatorname{disc}K\) is even. Consequently, \(\delta(Z)\) is even.
Adding a multiple of $H$ leaves $\delta(Z)$ unchanged, and the polar bilinear form of $q$ is
\begin{equation}\label{eq:polar}
\epsilon(Z_1, Z_2) = q(Z_1 + Z_2) - q(Z_1) - q(Z_2) \equiv Z_1 \cdot Z_2 + d_{Z_1} d_{Z_2} \pmod{2}.
\end{equation}
Thus, $q$ is a quadratic form on $A(X) / (2A(X) + \mathbb Z H)$.

The following observation is an immediate consequence
of Hassett's description of special cubic fourfolds
\cite[Definitions~3.1.3 and~3.2.1, Proposition~3.2.2]{Hassett00}.

\begin{lemma}
A cubic fourfold \(X\) belongs to \(\mathcal V\) if and only if there exists a 
class \(Z\in A(X)\) with \(q(Z)=1\).
\end{lemma}

\subsection{The Fano variety of lines and rational scrolls}

Let $\mathcal F=F_1(X)$ be the Fano variety of lines on $X$, with
universal family
\[
  \mathcal F \xleftarrow{p} \mathcal I \xrightarrow{u} X.
\]
By Beauville and Donagi~\cite{BeauvilleDonagi85}, $\mathcal F$ is an irreducible
holomorphic symplectic fourfold of $\mathrm{K3}^{[2]}$-type.
The Abel--Jacobi map
\[J_X=p_*u^*\colon H^4(X,\mathbb Z) \longrightarrow H^2(\mathcal F,\mathbb Z)\]
is an isomorphism of abelian groups~\cite[(3.2)]{Hassett00}.
By Poincar\'e duality, its transpose
\[
  u_*p^*\colon H_2(\mathcal F,\mathbb Z)
  \longrightarrow H^4(X,\mathbb Z)
\]
is also an isomorphism. For $Z\in A(X)$, let $\beta_Z$ be the
integral Hodge class in $H_2(\mathcal F,\mathbb Z)$ corresponding
to $Z$. Thus $u_*p^*\beta_Z=Z$, and the projection formula gives
\[
  J_X(Z')\cdot\beta_Z=Z'\cdot Z
  \qquad\text{for all } Z'\in H^4(X,\mathbb Z).
\]

Let $g=J_X(H)$ be the Pl\"ucker class. Write $q_{\mathrm{BB}}$ for
the Beauville--Bogomolov form and its dual, and
$(\, ,\,)_{\mathrm{BB}}$ for the associated bilinear pairing.
We have $q_{\mathrm{BB}}(g)=6$, and $J_X$ identifies $H^\perp$
with $g^\perp$ with a change of sign in the pairing.
Writing $Z=\frac{d_Z}{3}H+Z_0$ with $Z_0\in H^\perp_{\mathbb Q}$
and decomposing $Z'$ similarly, we obtain
\[
  \begin{aligned}
  (J_X(Z),J_X(Z'))_{\mathrm{BB}}
    &=\frac{2}{3}d_Zd_{Z'}-Z_0\cdot Z'_0\\
    &=d_Zd_{Z'}-Z\cdot Z',
  \end{aligned}
\]
where $d_{Z'}=H\cdot Z'$. Taking $Z=H$ gives
$(g,J_X(Z'))_{\mathrm{BB}}=2d_{Z'}$. Hence
\[
  \left(\frac{d_Z}{2}g-J_X(Z),J_X(Z')\right)_{\mathrm{BB}}
  =Z\cdot Z'.
\]
It follows that the Beauville--Bogomolov dual of $\beta_Z$ is
$\beta_Z^\vee=\frac{d_Z}{2}g-J_X(Z)$ in
$H^2(\mathcal F,\mathbb Q)$. In particular,
\begin{equation}\label{eq:curve-square}
  g\cdot\beta_Z=d_Z,\qquad
  q_{\mathrm{BB}}(\beta_Z)
  =\beta_Z^\vee\cdot\beta_Z
  =\frac{d_Z^2}{2}-Z^2
  =\frac{d_Z^2-2\delta(Z)}{6}.
\end{equation}

Let $C\subset\mathcal F$ be an integral rational curve with
normalization $\nu_C\colon\mathbb P^1\to C$. Pulling back the
universal family along $\nu_C$ gives a $\mathbb P^1$-bundle
\[
  \pi_C\colon Y_C=\mathbb P^1\times_{\mathcal F}\mathcal I
  \longrightarrow\mathbb P^1
\]
and an evaluation morphism $f_C\colon Y_C\to X$. The image
$S_C=f_C(Y_C)$ is an integral surface swept out by the lines
parametrized by $C$. Since $Y_C$ is rational, $S_C$ is unirational
and hence rational by Castelnuovo's criterion applied to a smooth
projective model. We call $S_C$ a \emph{rational scroll} and
$C$ its \emph{ruling}.

Let $\mu_C$ be the generic degree of $f_C$ onto $S_C$. Since
$\nu_C$ is birational, $u_*p^*[C]=(f_C)_*[Y_C]$. Pushing forward
to $X$ and intersecting with $H$ gives
\begin{equation}\label{eq:scroll-class}
  u_*p^*[C]=\mu_C[S_C],\qquad
  g\cdot C=\mu_C d_{S_C}.
\end{equation}
Thus the Pl\"ucker degree of the ruling is the degree of the
scroll counted with multiplicity $\mu_C$.

\begin{lemma}\label{lem:scroll-decomposition}
Let $Z\in A(X)$ and let $t$ be a positive integer satisfying
\[
  t\equiv d_Z\pmod{3},\qquad t^2>2\delta(Z).
\]
Then there exist integral rational curves $C_1,\ldots,C_k$
on $\mathcal F$, possibly repeated, such that
\[
  Z+\frac{t-d_Z}{3}H=\sum_{i=1}^k\mu_{C_i}[S_{C_i}],
  \qquad \sum_{i=1}^k g\cdot C_i=t.
\]
\end{lemma}

\begin{proof}
The congruence $t\equiv d_Z\pmod{3}$ ensures that
\[
  A=Z+\frac{t-d_Z}{3}H
\]
belongs to $A(X)$. Since $H^2=3$, we have $d_A=t$.
Moreover, adding a multiple of $H$ leaves $\delta$ unchanged,
so $\delta(A)=\delta(Z)$ and $q(A)=q(Z)$. By~\eqref{eq:curve-square},
\[
  g\cdot\beta_A=t>0,\qquad
  q_{\mathrm{BB}}(\beta_A)=\frac{t^2-2\delta(Z)}{6}>0.
\]
Write $\beta_A=m\beta_0$, where $m$ is a positive integer and
$\beta_0$ is primitive. Then $\beta_0$ is an integral Hodge class
of positive Beauville--Bogomolov square and positive Pl\"ucker
degree. By Mongardi and Ottem~\cite[Theorem~3.2]{MongardiOttem20}, $\beta_0$
is represented by an effective sum of rational curves. Repeating
each summand $m$ times, we obtain
\[
  \beta_A=\sum_{i=1}^k[C_i].
\]
Applying $u_*p^*$ and using~\eqref{eq:scroll-class} gives
$A=\sum_i\mu_{C_i}[S_{C_i}]$. Pairing with $g$ gives
$\sum_i g\cdot C_i=g\cdot\beta_A=t$.
\end{proof}

\subsection{The residual point}
We recall the classical third intersection point map
\cite[\S 3.5]{Kollar}, used in the context of cubic
fourfolds in \cite[Proposition~38]{Hassett16}.

Write $X=\{F=0\}$. For distinct points $a,b\in X$
such that the line $\overline{ab}$ is not contained
in $X$, let $a*b$ denote the residual intersection
point of $\overline{ab}$ with $X$.
 Writing $D_b F(a)$ for the directional derivative of $F$ at $a$ along $b$, the identity $F(\lambda a + \mu b) = \lambda \mu (\lambda D_b F(a) + \mu D_a F(b))$ produces \begin{equation}\label{eq:residual-pt}
a * b = [D_a F(b)\, a - D_b F(a)\, b],
\end{equation}
which is symmetric in $a, b$ as a point of $\PP^5$.

Since $Y_C$ is a $\mathbb P^1$-bundle over $\mathbb P^1$,
it is rational. By Mattuck~\cite{Mattuck}, its symmetric
square $\operatorname{Sym}^2 Y_C$ is also rational.
Similarly, for two rulings $C_1,C_2$, the product
$Y_{C_1}\times Y_{C_2}$ is rational. Thus, both
constructions have rational fourfolds as their sources.

\section{Odd-Degree Unirationality}\label{sec:unirat}
For an integral surface $S \subset X$, let $r_S$ denote the number of unordered
pairs of distinct points $a, b \in S$ such that the line $\overline{ab}$ passes
through a general point of $\mathbb{P}^5$. For distinct integral surfaces
$S, T \subset X$, define $r_{S,T}$ similarly using pairs in $S \times T$. These
ambient secant orders are the degrees of the evaluation maps from the respective
families of lines, taken to be $0$ if the map is not dominant.

\begin{proposition}\label{prop:secant-parity}
For integral surfaces in $X$, we have
\[
r_S \equiv q(S) \pmod{2}, \qquad r_{S,T} \equiv \epsilon(S,T) \pmod{2} \quad (S \neq T).
\]
If the corresponding order $r$ is positive, then the residual 
map~\eqref{eq:residual-pt}
is defined at a general point of $\operatorname{Sym}^2 S$ or $S \times T$,
respectively, and its degree $m$ satisfies $m \le r$ and $m \equiv r \pmod{2}$.
\end{proposition}

\subsection{The ordered incidence}
Choose resolutions $f_i \colon Y_i \to S_i \subset X$ by smooth projective
surfaces, using the same resolution when $S_1 = S_2$. Let $I$ be the ideal of
$Y_1 \times_X Y_2$ in $Y_1 \times Y_2$. On a projective birational model $W$ on
which $I$ is invertible, write
\[
I\mathcal{O}_W = \mathcal{O}_W(-D), \qquad l_i = f_i^* h, \qquad d_i = d_{S_i},
\]
suppressing pullbacks. The $2 \times 2$ minors of the two columns of homogeneous
coordinates generate $I$ locally; dividing them by a local equation of $D$
extends the line map to a morphism $W \to \operatorname{Gr}(2,6)$.

Let $\mathcal T$ be the pullback of the tautological
rank-two subbundle. Since $\mathcal T$ contains the line
subbundle corresponding to the first point and
$c_1(\mathcal T^\vee)=\ell_1+\ell_2-D$, its dual has
Chern roots $\ell_1$ and $\ell_2-D$. Set
\[
    \xi=c_1(\mathcal O_{\mathbb P(\mathcal T)}(1)),
    \qquad
    I_j=\int_W\ell_1^{4-j}D^j
    \quad (2\le j\le4).
\]
Using $\ell_1D=\ell_2D$ and $\ell_i^3=0$, the projective
bundle formula gives
\begin{equation}\label{eq:ordered-incidence}
\begin{aligned}
    R_{\mathrm{ord}}
    &=\int_{\mathbb P(\mathcal T)}\xi^5
      =\int_W\sum_{i=0}^4
      \ell_1^i(\ell_2-D)^{4-i}\\
    &=d_1d_2+10I_2-5I_3+I_4.
\end{aligned}
\end{equation}

The inverse image of $\Delta_X\subset X\times X$ on $W$
is the Cartier divisor $D$. Since
$N_{\Delta_X/(X\times X)}\simeq T_X$, the refined
intersection formula
\cite[\S\S4.2, 6.1--6.2]{Fulton98} gives
\begin{equation}\label{eq:refined-intersection}
    S_1\cdot S_2
    =\int_W\left\{
        f_1^*c(T_X)\frac{D}{1+D}
    \right\}_4
    =-6I_2+3I_3-I_4,
\end{equation}
where we use $c_1(T_X)=3h$, $c_2(T_X)=6H$, and
$f_1^*c_3(T_X)=0$. Combining
\eqref{eq:ordered-incidence} and
\eqref{eq:refined-intersection}, we obtain
\begin{equation}\label{eq:ordered-degree}
    R_{\mathrm{ord}}
    =d_1d_2-S_1\cdot S_2+4I_2-2I_3.
\end{equation}

For distinct surfaces, $R_{\mathrm{ord}}=r_{S_1,S_2}$,
which proves the mixed congruence by~(1).
For $S_1=S_2=S$, we have $R_{\mathrm{ord}}=2r_S$,
so it remains to determine the parity of $I_3$.

\subsection{Secants to a single surface}

\begin{lemma}\label{lem:secant-order}
Let $S\subset X$ be an integral surface,
$f\colon Y\to S$ a resolution, and $L=f^*h$.
Then
\begin{equation}\label{eq:secant-order}
    r_S=\frac{d_S^2-S^2}{2}
        -2d_S-L\cdot K_Y-e
\end{equation}
for some nonnegative even integer $e$.
\end{lemma}

\begin{proof}
With the notation of Section~3.1, set
\[
    B=\operatorname{Bl}_{\Delta_Y}(Y\times Y),
    \qquad I\mathcal O_B=\mathcal O_B(-E)J,
    \qquad W=\operatorname{Bl}_J B,
\]
where $E$ is the exceptional divisor of the first blowup.
Let $P$ be the exceptional divisor of the second blowup,
so that $D=E+P$, with $E$ also denoting its pullback to $W$.

The zero scheme of $J$ has dimension at most two,
and its surface components map to points of $X$.
Indeed, off $E$ it parametrizes distinct points with
the same image, and $f$ has only finitely many
positive-dimensional fibers. On $E=\mathbb P(T_Y)$,
it is defined by $df_y(v)=0$. This determines a unique
direction at a rank-one point, while every curve along
which $df$ vanishes is contracted.

Thus $P$ pushes forward to zero on $B$, and $P^2$
pushes forward to a cycle supported over finitely many
points of $X$. By the projection formula and
$\mathcal O_E(E)\simeq\mathcal O_{\mathbb P(T_Y)}(-1)$,
we obtain
\[
    I_2=-d_S,\qquad
    I_3=L\cdot K_Y+e,\qquad
    e=\int_W\ell_1P^3.
\]
Substitution into~\eqref{eq:ordered-degree} gives
\eqref{eq:secant-order}.

A general hyperplane cuts $P$ in an effective
two-cycle supported over finitely many points of $B$.
Since $\mathcal O_W(-P)$ is relatively ample over $B$,
\[
    e=\int_{\ell_1P}c_1(\mathcal O_W(-P))^2\ge0.
\]

It remains to prove that $e$ is even.
Let $\iota$ be the involution induced by exchanging
the two factors of $Y\times Y$, and set
\[
    \rho\colon B\to\bar B=B/\langle\iota\rangle,
    \qquad \bar J=(\rho_*J)^\iota.
\]
We claim that $\rho$ is finite flat of degree two and
$J=\bar J\mathcal O_B$. Both assertions hold off $E$,
where the action is free.

Near $(y,[v])\in E$, choose a local parameter $s$
with $ds_y(v)\ne0$. Then
$\lambda=s(y_1)-s(y_2)$ is an anti-invariant local
equation of $E$. Since $\iota$ fixes $E$ pointwise,
every anti-invariant function is divisible by $\lambda$
with invariant quotient. Hence locally
\[
    \rho_*\mathcal O_B
    =\mathcal O_{\bar B}\oplus\lambda\mathcal O_{\bar B}.
\]
Moreover, if $f_j$ are affine coordinates of $f$, the
invariant functions
\[
    \frac{f_j(y_1)-f_j(y_2)}{\lambda}
\]
generate $J$, proving the claim.

Let $\bar W=\operatorname{Bl}_{\bar J}\bar B$ with
exceptional divisor $\bar P$. By flat base change,
\[
    W=\bar W\times_{\bar B}B.
\]
The morphism $P\to\bar P$ is the quotient, finite flat
of degree two, since taking invariants commutes with
base change by averaging. As $I\mathcal O_P=0$, the two
maps to $X$ agree on $P$ and descend to
$\bar f\colon\bar P\to X$. The projection formula gives
\[
    e=2\int_{\bar P}\bar f^*h\,
    c_1(\mathcal O_{\bar P}(\bar P))^2.
\]
\end{proof}

Since $L\cdot K_Y\equiv d_S\pmod 2$ by Riemann--Roch,
Lemma~\ref{lem:secant-order} gives
\[
    r_S\equiv\frac{d_S^2-S^2}{2}-d_S
    \equiv q(S)\pmod 2.
\]

\subsection{From the ambient secant order to the residual degree}

\begin{lemma}\label{lem:vertical-even}
For every divisor $A$ on $\mathcal{F}$, the coefficient of $[X]$ in
$u_* p^*[A]$ is even.
\end{lemma}

\begin{proof}
For general $x\in X$, let $C_x\subset\mathcal F$ be the
curve of lines through $x$. The surface swept out by these
lines is cut out on $X$ by
\[
    D_yF(x)=D_xF(y)=0.
\]
Indeed, for $y\ne x$, these equations are equivalent to
$\overline{xy}\subset X$, and the evaluation map is
an isomorphism away from $x$. Since the two equations
have degrees $1$ and $2$ in $y$, respectively, we obtain
\[
    u_*p^*[C_x]=2H.
\]
Writing $[A]=J_X(U)$, the coefficient of $[X]$ in
$u_*p^*[A]$ is therefore
\[
    [A]\cdot[C_x]
    =U\cdot u_*p^*[C_x]
    =2U\cdot H,
\]
which is even.
\end{proof}

\begin{proof}[Conclusion of the proof of Proposition~\ref{prop:secant-parity}]
Let $B_0$ be the normalization of the closure of the graph of the line map from
$\operatorname{Sym}^2 S$ or $S \times T$ to $\operatorname{Gr}(2,6)$, and let
$\pi \colon \mathcal{I}_0 \to B_0$ be the pullback of the universal line with
evaluation $v \colon \mathcal{I}_0 \to \mathbb{P}^5$. Since $r > 0$, $v$ is
dominant, the general line is not contained in $X$, and $v_*(v^* X) = r[X]$.

On the generic line, $X$ cuts out the sum of the degree-$2$ endpoint divisor
(defined over the function field of $B_0$ also for unordered pairs) and the
residual point. The closure of the endpoint divisor pushes forward to zero
(mapping into $S \cup T$), while the closure of the residual point pushes
forward to $m[X]$. Each remaining component of $v^* X$ is the full inverse
image of a prime divisor $B_j \subset B_0$ parametrizing lines in $X$. Letting
$n_j$ be its multiplicity and $\gamma_j \colon B_j \to \mathcal{F}$ the induced
map, flat base change gives
\[
(r - m)[X] = u_* p^*\!\left(\sum_j n_j (\gamma_j)_*[B_j]\right).
\]
Thus $r - m$ is nonnegative by effectivity and even by
Lemma~\ref{lem:vertical-even}.
\end{proof}

\begin{remark}
The correction term $e$ in~\eqref{eq:secant-order}
need not vanish. Consider the cubic surface section
singular along a line in \cite[Example~42]{Hassett16}.
Here $d_S=S^2=3$ and $r_S=0$. Since a general
hyperplane section has rational normalization,
adjunction gives $L\cdot K_Y=-5$. Thus
\eqref{eq:secant-order} yields $e=2$.
\end{remark}

\subsection{Degree bound}

\begin{lemma}\label{lem:degree-bound}
For any integral surface $S\subset X$, we have
\[
    r_S\le
    \frac{d_S^2}{3}-\frac{\delta(S)}6-d_S+2.
\]
\end{lemma}

\begin{proof}
With the notation of Lemma~\ref{lem:secant-order},
a general member of $|L|$ is smooth and irreducible
by Bertini's theorem. Hence adjunction gives
$L\cdot K_Y\ge-d_S-2$. Since $e\ge0$,
\eqref{eq:secant-order} yields
\[
    r_S\le\frac{d_S^2-S^2}{2}-d_S+2
    =\frac{d_S^2}{3}-\frac{\delta(S)}6-d_S+2.
\]
\end{proof}

\subsection{Proofs of Theorem~\ref{thm:main} and Corollary~\ref{cor:single-scroll}}

\begin{proof}[Proof of Theorem~\ref{thm:main}]

Since $X\in\mathcal V$, Lemma~2.1 gives a class $Z\in A(X)$
with $q(Z)=1$. Choose a positive integer $t$ satisfying
\[
    t\equiv d_Z\pmod 3,
    \qquad t^2>2\delta(Z).
\]
Let $C_1,\ldots,C_k$ be the rational curves obtained from
Lemma~2.2. Set
\[
    Y_i=Y_{C_i},\qquad S_i=S_{C_i},\qquad
    \mu_i=\mu_{C_i},\qquad Z_i=\mu_i[S_i].
\]
Since $\sum_i Z_i\equiv Z\pmod{\mathbb Z H}$, expanding $q$
using~(1) gives
\begin{equation}\label{eq:parity-expansion}
    1=\sum_i q(Z_i)+\sum_{i<j}\epsilon(Z_i,Z_j)
    \quad\text{in }\mathbb Z/2\mathbb Z.
\end{equation}

If $q(Z_i)=1$ for some $i$, then $\mu_i$ is odd and
$q(S_i)=1$. By Proposition~3.1, the residual map
$\operatorname{Sym}^2 S_i\dashrightarrow X$ is dominant
of odd degree. Hence so is the composition
\[
    \Phi\colon \operatorname{Sym}^2 Y_i
    \longrightarrow \operatorname{Sym}^2 S_i
    \dashrightarrow X,
\]
since the first map has degree $\mu_i^2$.

Otherwise, \eqref{eq:parity-expansion} gives
$\epsilon(Z_i,Z_j)=1$ for some $i<j$. Thus $\mu_i$ and
$\mu_j$ are odd and $\epsilon(S_i,S_j)=1$. In particular,
$S_i\ne S_j$ since $\epsilon$ is alternating.
By Proposition~3.1, the composition
\[
    \Phi\colon Y_i\times Y_j
    \longrightarrow S_i\times S_j
    \dashrightarrow X
\]
is dominant of odd degree, since the first map has degree
$\mu_i\mu_j$.

In either case, the source is a rational fourfold by
Section~2.3. Precomposing with a birational map from
$\mathbb P^4$ gives the required parametrization.
\end{proof}

\begin{proof}[Proof of Corollary~\ref{cor:single-scroll}]

For a nonconstant morphism $\nu\colon\mathbb P^1\to\mathcal F$,
set
\[
    B_\nu=u_*p^*\nu_*[\mathbb P^1]\in A(X).
\]
We first establish the existence of such a morphism satisfying
\begin{equation}\label{eq:bounded-ruling}
    d_{B_\nu}\le t,\qquad q(B_\nu)=1,\qquad
    \delta(B_\nu)\ge d.
\end{equation}

Suppose that $\operatorname{rk}A(X)=2$. Then
$A(X)=\mathbb ZH\oplus\mathbb ZZ$ with $\delta(Z)=d$.
Since $d_Z^2\equiv-d\equiv t^2\pmod 3$, we may choose
the sign of $Z$ so that $d_Z\equiv t\pmod 3$.
By Lemma~2.2, there exist integral rational curves
$C_1,\ldots,C_r\subset\mathcal F$ such that
\[
    Z+\frac{t-d_Z}{3}H=\sum_{i=1}^r Z_i,
    \qquad \sum_{i=1}^r d_{Z_i}=t,
\]
where $Z_i=\mu_{C_i}[S_{C_i}]$.
Writing $Z_i=a_iH+b_iZ$, we obtain $\sum_i b_i=1$.
Hence $b_i$ is odd for some $i$, so
\[
    \delta(Z_i)=b_i^2d\ge d,\qquad q(Z_i)=1.
\]
Since $d_{Z_i}\le t$, the normalization
$\nu_{C_i}\colon\mathbb P^1\to C_i\subset\mathcal F$
satisfies~\eqref{eq:bounded-ruling}.

Let $U_d\subset|\mathcal O_{\mathbb P^5}(3)|_{\mathrm{sm}}$
be the inverse image of $\mathcal C_d$.
Nonconstant morphisms $\nu\colon\mathbb P^1\to F_1(X)$
of Pl\"ucker degree at most $t$ form a family of finite
type over $U_d$. The relative incidence correspondence
defines the classes $B_\nu$ as a section of the pulled-back
integral cohomology local system. Thus $d_{B_\nu}$ and
$\delta(B_\nu)$ are locally constant.
By Chevalley's theorem, the locus in $\mathcal C_d$
admitting a morphism satisfying~\eqref{eq:bounded-ruling}
is constructible. It contains every rank-two member,
and hence a very general member of $\mathcal C_d$
\cite[Proposition~12]{Hassett16}. It therefore contains
a nonempty Zariski-open subset of $\mathcal C_d$.

Now let $\nu$ satisfy~\eqref{eq:bounded-ruling}, and let
$k$ be its degree onto its image $C\subset\mathcal F$.
By~(3),
\[
    B_\nu=k\mu_C[S_C],\qquad
    g\cdot C=\frac{d_{B_\nu}}{k}\le t.
\]
Since $q(B_\nu)=1$, both $k$ and $\mu_C$ are odd,
and $q(S_C)=1$. By Proposition~3.1, the composition
\[
    \Phi\colon\operatorname{Sym}^2Y_C
    \longrightarrow\operatorname{Sym}^2S_C
    \dashrightarrow X
\]
is dominant of odd degree.

Set $p=k\mu_C$, $a=d_{S_C}$, and $j=pa=d_{B_\nu}$.
Since $r_{S_C}>0$, the secants to $S_C$ fill
$\mathbb P^5$. Thus $S_C$ is nondegenerate and $a\ge4$.
In particular,
\[
    p^2(a-2)-(j-2)
    =(p-1)\bigl(p(a-2)-2\bigr)\ge0.
\]
Using Proposition~3.1, Lemma~3.4, and
$\delta(B_\nu)=p^2\delta(S_C)$, we obtain
\[
\begin{aligned}
    \deg\Phi
    &\le p^2r_{S_C}\\
    &\le \frac{j^2}{3}-\frac{\delta(B_\nu)}6
         -p^2(a-2)\\
    &\le \frac{j^2}{3}-\frac d6-j+2\\
    &\le \frac{t^2}{3}-\frac d6-t+2,
\end{aligned}
\]
where the last inequality follows from $4\le j\le t$.
The source is rational by Section~2.3.
\end{proof}

\end{document}